\pdfoutput=1
\documentclass[11pt]{amsart}

\usepackage{amsmath,amssymb,amsthm,mathtools}
\usepackage[a4paper,margin=1.15in]{geometry}
\usepackage[colorlinks=true,linkcolor=blue,citecolor=blue,urlcolor=blue]{hyperref}

\numberwithin{equation}{section}

\newtheorem{theorem}{Theorem}[section]
\newtheorem{proposition}[theorem]{Proposition}
\newtheorem{lemma}[theorem]{Lemma}
\newtheorem{corollary}[theorem]{Corollary}
\theoremstyle{remark}
\newtheorem{remark}[theorem]{Remark}

\newcommand{\sumflat}{\sideset{}{^{\flat}}\sum}
\newcommand{\leg}[2]{\Bigl(\frac{#1}{#2}\Bigr)}        % Jacobi symbol, display size
\newcommand{\tleg}[2]{\bigl(\tfrac{#1}{#2}\bigr)}       % Jacobi symbol, text size
\newcommand{\one}{\mathbf{1}}
\newcommand{\R}{\mathbb{R}}
\newcommand{\Z}{\mathbb{Z}}

\newcommand{\E}{\mathbb{E}}
\newcommand{\cN}{\mathcal{N}}
\newcommand{\cS}{\mathcal{S}}
\newcommand{\cT}{\mathcal{T}}
\newcommand{\cP}{\mathcal{P}}
\newcommand{\cB}{\mathcal{B}}

\newcommand{\Bsf}{\mathcal{B}_{\mathrm{sf}}}
\newcommand{\dd}{\,\mathrm{d}}
\newcommand{\eps}{\varepsilon}
\newcommand{\K}{K_{n_1,n_2}}
\newcommand{\F}{F_{n_1,n_2}}
\newcommand{\wh}{\widehat}
\newcommand{\wt}{\widetilde}

\begin{document}

\title{The quadratic large sieve on dyadic intervals}

\author{Yujiao Jiang}

\address{Yujiao Jiang\\
    School of Mathematics and Statistics
    \\
    Shandong University
    \\
    Weihai
    \\
    Shandong 264209
    \\
    China}
\email{yujiaoj@sdu.edu.cn}

\author{Yuk-Kam Lau}
\address{Yuk-Kam Lau\\
     Department of Mathematics
     \\
     The University of Hong Kong 
     \\
     Pokfulam Road  
     \\
     Hong Kong
     \\
     China}
\email{yklau@maths.hku.hk}

\author{Ziyang Tang}
\address{Ziyang Tang\\
    School of Mathematics 
    \\
    Shandong University
    \\
    Jinan
    \\
    Shandong 250100
    \\
    China}
\email{ziyangtang@mail.sdu.edu.cn}


\begin{abstract}
Let $M,N\ge1$, and let $(a_n)$ be a complex sequence supported on the
odd squarefree integers in $[N,2N)$. We prove that the sum of
$\bigl|\sum_n a_n\tleg{m}{n}\bigr|^2$ over squarefree $m\in[M,2M)$
is at most $25(M+N)\sum_n|a_n|^2$. This bound is sharp up to the constant.
\end{abstract}

\maketitle

\section{Introduction}

The classical multiplicative large sieve inequality \cite{Gal,Mon} (see
also \cite[Chapter~7]{IK}) bounds the mean square of the character sums
$\sum_{n\le N}a_n\chi(n)$, taken over all primitive Dirichlet characters
$\chi$ of conductor at most $M$, by $(M^2+N-1)\sum_{n\le N}|a_n|^2$. There are
$\asymp M^2$ such characters, but only $\asymp M$ of them are quadratic. This leads naturally to the question of whether an analogous mean-square estimate for quadratic characters has
$M+N$ in place of $M^2+N$. 

We write $m\sim M$ for $M\le m<2M$, and a superscript $\flat$ on a sum restricts it to positive squarefree integers. A sum with no indicated range runs over the support of the summand. Following earlier work on mean values of real character sums by Elliott \cite{Ell}, Forti and Viola \cite{FV}, and Jutila \cite{Jut1,Jut2}, Heath-Brown \cite[Theorem~1]{HB} proved the quadratic large sieve inequality
\begin{equation}\label{eq:HB}
\sumflat_{\substack{m\le M\\ 2\nmid m}}\,
\biggl|\,\sumflat_{\substack{n\le N\\ 2\nmid n}} a_n\leg{m}{n}\biggr|^2
\ll_{\eps}(MN)^{\eps}(M+N)\sumflat_{\substack{n\le N\\ 2\nmid n}}|a_n|^2
\end{equation}
for all $M,N\ge1$ and every $\eps>0$. The estimate \eqref{eq:HB} is a
basic tool in the study of moments and non-vanishing of quadratic twists of
$L$-functions \cite{HB,Sou,SY} and of the $4$-ranks of class groups \cite{FK}. Recently, Liu \cite[Theorem~1]{Liu} made Heath-Brown's recursive argument explicit on dyadic intervals: there is an absolute constant $c_0>0$ such
that, for all $M,N\ge1$ and every $\eps>0$,
\begin{equation}\label{eq:Liu}
\sumflat_{\substack{m\sim M\\ 2\nmid m}}\,
\biggl|\,\sumflat_{\substack{n\sim N\\ 2\nmid n}} a_n\leg{m}{n}\biggr|^2
\le \exp_4(c_0\eps^{-1})\,(MN)^{\eps}(M+N)
\sumflat_{\substack{n\sim N\\ 2\nmid n}}|a_n|^2,
\end{equation}
where $\exp_4$ denotes the fourfold iterated exponential.

In this paper we remove the factor $(MN)^{\eps}$ on dyadic intervals. More
precisely, we show that the factor $\exp_4(c_0\eps^{-1})(MN)^{\eps}$ in
\eqref{eq:Liu} may be replaced by the constant~$25$.

\begin{theorem}\label{thm:main}
Let $M,N\ge1$, and let $(a_n)$ be any complex numbers. Then
\[
\sumflat_{m\sim M}\,\Bigl|\sumflat_{\substack{n\sim N\\ 2\nmid n}}a_n\leg{m}{n}\Bigr|^2
\le 25\,(M+N)\sumflat_{\substack{n\sim N\\ 2\nmid n}}|a_n|^2 .
\]
\end{theorem}

\begin{remark}\label{rem:sharp}
The order of magnitude $M+N$ in Theorem~\ref{thm:main} cannot be improved. We
show in Section~\ref{sec:sharp} that, for large $M$ and $N$, the left-hand
side is $\gg M\sum_n|a_n|^2$ when $(a_n)$ is supported on a suitable single
integer $n_0$, and is $\gg N\sum_n|a_n|^2$ when
$a_n=\tleg{m_0}{n}\one_{(n,m_0)=1}$ for a suitable $m_0\sim M$. We have made
no attempt to optimize the constant~$25$.

Note also that even values of $m$ are admitted in Theorem~\ref{thm:main}.
Since $\tleg{4m}{n}=\tleg{m}{n}$ for odd $n$, and since
$\tleg{-1}{n}=(-1)^{(n-1)/2}$ may be absorbed into $a_n$, the theorem applies
directly to sums over fundamental discriminants, odd or even and of either
sign.
\end{remark}

Summing Theorem~\ref{thm:main} over dyadic blocks gives an estimate on initial
intervals in which $(MN)^{\eps}$ in \eqref{eq:HB} is replaced by a single
logarithm.

\begin{corollary}\label{cor:initial}
Let $M,N\ge2$, and let $(a_n)$ be arbitrary complex numbers. Then
\[
\sumflat_{m\le M}\,
\biggl|\,\sumflat_{\substack{n\le N\\ 2\nmid n}} a_n\leg{m}{n}\biggr|^2
\ll (M\log N+N\log M)
\sumflat_{\substack{n\le N\\ 2\nmid n}}|a_n|^2 .
\]
\end{corollary}

\begin{proof}
We may assume that $a_n=0$ unless $n\le N$ is odd and squarefree. Let $U$ and
$V$ run over powers of~$2$. For each $U$, Minkowski's inequality,
Theorem~\ref{thm:main}, and the Cauchy--Schwarz inequality give
\begin{align*}
\sumflat_{m\sim U}\,\Bigl|\sumflat_{\substack{n\leq N\\ 2\nmid n}}a_n\leg{m}{n}\Bigr|^2
&\le\biggl(\,\sum_{V\le N}\Bigl(\,\sumflat_{m\sim U}\,
\Bigl|\sumflat_{\substack{n\sim V\\ 2\nmid n}}a_n\leg{m}{n}\Bigr|^2\Bigr)^{1/2}\biggr)^{2}\\
&\le 25\,\Bigl(\,\sum_{V\le N}(U+V)\Bigr)\sum_{V\le N}\,\sumflat_{\substack{n\sim V\\ 2\nmid n}}|a_n|^2
\ll(U\log N+N)\sumflat_{\substack{n\leq N\\ 2\nmid n}}|a_n|^2 ,
\end{align*}
and the corollary follows on summing over $U\le M$.
\end{proof}

\begin{remark}\label{rem-HB-squareroot}
For $M,N\ge 2$, we define
\[
\Delta(M,N)
=\sup_{\sum\limits_n|a_n|^2=1} \;
\sumflat_{m\le M}
\Bigl|
\sumflat_{\substack{n\le N\\2\nmid n}}
a_n\leg{m}{n}
\Bigr|^2.
\]
In a subsequent paper \cite{JLT-2026}, we determine the order of magnitude of $\Delta(M,N)$. More precisely, writing $X=\max\{M,N\}$ and $Y=\min\{M,N\}$, we show that
\[
\Delta(M,N)
\asymp X\min\left\{
\sqrt{\log X},\,
\frac{\log X}{1+\log(X/Y)}
\right\}.
\]
 In particular, somewhat surprisingly,
\[
\Delta(M,M)\asymp M\sqrt{\log M}.
\]
Thus, when $M=N$, the logarithmic factor in Corollary~\ref{cor:initial} can be replaced by its square root, and this is best possible.
\end{remark}

For bilinear forms with bounded coefficients, on the other hand, the dyadic
blocks can be summed without loss in the squarefree case. Define
\[
\cB(M,N)=\sup_{|\alpha_m|,\,|\beta_n|\le1}\,
\biggl|\sum_{\substack{m\le M,\ n\le N\\ 2\nmid mn}}
\alpha_m\beta_n\leg{m}{n}\biggr| ,
\]
and let $\Bsf(M,N)$ denote the same supremum taken over sequences
$(\alpha_m)$ and $(\beta_n)$ supported on squarefree integers.

\begin{corollary}\label{cor:bilinear}
For $M,N\ge2$ we have
\begin{equation}\label{eq:Bsf}
\Bsf(M,N)\asymp M\sqrt{N}+N\sqrt{M}.
\end{equation}
Without the squarefree restriction,
\begin{equation}\label{eq:B}
M\sqrt{N\log(2N)}+N\sqrt{M\log(2M)}\ll\cB(M,N)
\ll M\sqrt{N}\,\log(2N)+N\sqrt{M}\,\log(2M).
\end{equation}
\end{corollary}

Earlier unconditional estimates for $\cB(M,N)$ include
\begin{align*}
\cB(M,N)&\ll\bigl(M+N\sqrt{M}\bigr)\sqrt{N\log(2N)},\\
\cB(M,N)&\ll\bigl(MN^{5/6}+M^{5/6}N\bigr)\bigl(\log(3MN)\bigr)^{7/6}.
\end{align*}
The first estimate follows from the argument of Heath-Brown \cite[pp.~236--237]{HB} and the second is due to Friedlander and Iwaniec
\cite[Lemma~2]{FI}. See also Fouvry and Kl\"uners \cite[Lemma~15]{FK}, and
Wilson \cite{Wil} for the case in which one of the weights is multiplicative.
The lower bound in \eqref{eq:B} is obtained by assigning a common random sign
to all odd integers with the same squarefree part. Combined with Heath-Brown’s estimate, it yields \[
\mathcal{B}(M,N) \asymp
    M\sqrt{N\log(2N)} + N\sqrt{M\log(2M)}
\]
whenever $M \gg N^{2}$. By quadratic reciprocity, the same
conclusion holds when $N \gg M^{2}$. 
%Thus the true order of magnitude of $\mathcal{B}(M,N)$ remains open only in the transition range $M^{1/2} \ll N \ll M^{2}$, where \eqref{eq:B} determines it up to a factor of $\sqrt{\log(2\min\{M,N\})}$.

\begin{remark}
The result in Remark \ref{rem-HB-squareroot}
also leads to a further improvement of the upper bound in \eqref{eq:B}.
More precisely, writing $X=\max\{M,N\}$ and $Y=\min\{M,N\}$,
we obtain
\[
\mathcal B(M,N)
\ll X\sqrt{Y\log(2Y)}
\Bigl(
1+\log\frac{1+\log X}{1+\log(X/Y)}
\Bigr).
\]
In particular, for any fixed $0<\delta<1$, we have
\[
\mathcal B(M,N)
\asymp_\delta X\sqrt{Y\log(2Y)}
\qquad (Y\le X^{1-\delta}).
\]
Thus the lower bound in \eqref{eq:B} is of the correct order of
magnitude whenever the two variables are separated by a fixed
power. Even in the case $M=N$, the new upper bound differs
from the lower bound in \eqref{eq:B} by only a factor of order
$\log\log M$. It would be interesting to determine whether
this remaining factor can be removed.
\end{remark}

\subsection{Idea of the proof}
We construct a quadratic form that dominates the mean square in
Theorem~\ref{thm:main} up to an absolute factor. With a suitable choice of weights,
its Poisson dual is non-negative and cancels the off-diagonal terms
exactly. Thus we may discard the dual sum, of length about $N^2/M$,
even in the critical range $M\asymp N$.

Suppose first that $(a_n)$ is supported on odd squarefree $n\sim N$ in a
single residue class modulo~$4$. Writing $d$ for $m$ and expanding the square in Theorem~\ref{thm:main},
we encounter
the character $\bigl(\frac{d}{n_1}\bigr)\bigl(\frac{d}{n_2}\bigr)$
of conductor $\ell=n_1n_2/g^2\equiv 1\pmod 4$, where $g=(n_1,n_2)$. In particular, $\ell\equiv1\pmod4$.
When $g>1$, the character is imprimitive modulo~$n_1n_2$ and and is no longer fixed by the normalized finite Fourier transform. 
It is worth mentioning that one of the main inputs of our work is noticing that the restriction to squarefree $m$ gives us the freedom to modify the character
elsewhere. At each prime $p\mid g$ we replace the local factor
$\one_{p\nmid d}$ by $\one_{p\nmid d}+p\,\one_{p^2\mid d}$.
The resulting periodic function $\F(d)$ agrees with the character on squarefree integers. 

For an even weight $f$ with $\widehat f=-f$ and $f(0)<0$, put
$K_{n_1,n_2}(Y)=\sum_{d\ge 1}F_{n_1,n_2}(d)f(d/Y)$.
Since $F_{n_1,n_2}(0)=n_1\mathbf{1}_{n_1=n_2}$, Poisson summation gives
\[
  K_{n_1,n_2}(Y)
  +\frac{Y}{\sqrt{n_1n_2}}\,
   K_{n_1,n_2}\Bigl(\frac{n_1n_2}{Y}\Bigr)
  =\frac{|f(0)|}{2}(Y+n_1)\mathbf{1}_{n_1=n_2}.
\]

The weight $f$ necessarily changes sign, since
$\int_{\mathbb R}f(x)\,\dd x=-f(0)>0$.
To recover positivity, we write $d=rb^2$ with $r$ squarefree and expand
the local factors. Grouping the terms according to divisors $h$ of $b$
expresses the quadratic form with kernel $K_{n_1,n_2}(Y)$ as a sum
of squares with weights proportional to $W(rh^2/Y)$, where
$W(x)=\sum_{b\ge 1}\frac{\varphi(b)}{b}f(b^2x)$.
For $h=1$ the inner sums are the original character sums.

For the dual sum, however, positivity of $W$ alone does not suffice, since the
weight $W(rh^2Y/(n_1n_2))$ couples $n_1$ and $n_2$.
We therefore construct $f$ by Mellin inversion so that
\[
  \sqrt{x}\,W(x)=\int_{\mathbb R}
   \exp\Bigl(-\frac{(\log x-t)^2}{4}\Bigr)\,\dd\nu(t)
\]
for some finite positive measure $\nu\ne 0$. In particular, $W(x)>0$ for $x>0$.

On the other hand, we insert the factor
\[
\exp\Bigl(-\frac{(\log n_1-\log n_2)^2}{4}\Bigr),
\]
which equals $1$ on the diagonal. Its exponent combines with that
in the representation of $W$ to separate $n_1$ and $n_2$.
Indeed, writing $w=(\log(rh^2Y)-t)/2$, we have
\[
(\log n_1-\log n_2)^2
+(\log n_1+\log n_2-2w)^2
=2(\log n_1-w)^2+2(\log n_2-w)^2.
\]
This expresses the dual sum as an integral of squares. In the original sum we absorb the one-variable factors into the
coefficients and expand the remaining exponential. This gives
squares of sums with coefficients $a_nu_n^j$, where $u_n=\log(n/(\sqrt2\,N))$.
For $n\sim N$ and $r\sim M$ the weights cost at most an absolute
constant. By positivity we may discard the dual sum and retain
only the squares with $j=0$, $h=1$ and $r\sim M$.

\subsection{Notation and organization}
Throughout, $p$ denotes a prime, $\mu$ the M\"obius function, $\varphi$ Euler's totient function, $(m,n)$ the greatest common divisor of $m$ and $n$, and
$\one_E$ the indicator function of a condition~$E$. The symbol $\tleg{d}{n}$ is
the Jacobi symbol for odd $n\ge1$; thus $\tleg{d}{1}=1$ for every integer $d$,
and $\tleg{0}{n}=0$ for $n>1$. Implied constants in $\ll$, $\gg$, $\asymp$,
and $O(\cdot)$ are absolute unless a dependence is indicated by a subscript.
We write $e(t)=e^{2\pi it}$, and we normalize the Fourier and Mellin
transforms by
\[
\wh f(y)=\int_{\R}f(x)e(-xy)\dd x ,\qquad
\wt f(s)=\int_0^{\infty}f(x)x^{s}\,\frac{\mathrm{d}x}{x}.
\]

In Section~\ref{sec:proof} we state the required properties of $f$ and $W$
(Proposition~\ref{prop:weight}) and deduce Theorem~\ref{thm:main} from three
lemmas, which are then proved. Section~\ref{sec:weight} contains the
construction of $f$ and the proof of Proposition~\ref{prop:weight}. In
Section~\ref{sec:sharp} we show that Theorem~\ref{thm:main} is sharp and prove
Corollary~\ref{cor:bilinear}.

\section{Proof of Theorem~\ref{thm:main}}\label{sec:proof}

The proof rests on the following proposition, which is established in
Section~\ref{sec:weight}.

\begin{proposition}\label{prop:weight}
There exists a continuous, real, even function $f$ on $\R$ with
\[
f(0)<0,\qquad f(x)\ll(1+|x|)^{-3/2},\qquad \wh f=-f,
\]
such that the function
\begin{equation}\label{eq:Wdef}
W(x)=\sum_{b\ge1}\frac{\varphi(b)}{b}\,f(b^2x)\qquad(x>0)
\end{equation}
has the following two properties.
\begin{enumerate}
\item[\textup{(i)}] There is a non-zero finite positive Borel measure $\nu$ on
$\R$ such that, for all $x>0$,
\begin{equation}\label{eq:Wrep}
\sqrt{x}\,W(x)=\int_{\R}\exp\Bigl(-\frac{(\log x-t)^2}{4}\Bigr)\dd\nu(t).
\end{equation}
\item[\textup{(ii)}] We have
\begin{equation}\label{eq:const}
\frac{2\,|f(0)|\exp\bigl((\log2)^2/8\bigr)}{\min_{1/2\le x\le1}W(x)}<25 .
\end{equation}
\end{enumerate}
\end{proposition}

By \eqref{eq:Wrep}, the function $W$ is continuous and strictly positive on
$(0,\infty)$.

\subsection{Three lemmas and the deduction of Theorem~\ref{thm:main}}
Let $\cN$ be a finite set of odd squarefree positive integers, all lying in
the same residue class modulo~$4$. For $n_1,n_2\in\cN$ put
\[
g=(n_1,n_2),\qquad \ell=\frac{n_1n_2}{g^2}.
\]
Then $\ell$ is squarefree and coprime to $g$. Moreover, $\ell\equiv1\pmod4$ because
$n_{1}n_{2}\equiv g^2\equiv1\pmod 4$. For $d\in\Z$ and $Y>0$
we define
\begin{equation}\label{eq:FKdef}
\F(d)=\leg{d}{\ell}\prod_{p\mid g}
\bigl(\one_{p\nmid d}+p\,\one_{p^2\mid d}\bigr),
\qquad
\K(Y)=\sum_{d\ge1}\F(d)\,f\Bigl(\frac dY\Bigr).
\end{equation}
Since $|\F(d)|\le g$, the series converges absolutely by the decay of~$f$. If
$d$ is squarefree, then $p^2\nmid d$ for every $p$, and therefore
\begin{equation}\label{eq:Fsqfree}
\F(d)=\leg{d}{\ell}\one_{(d,g)=1}=\leg{d}{n_1}\leg{d}{n_2}.
\end{equation}

We shall use three properties of the kernel $\K$. The first is a duality relation.

\begin{lemma}\label{lem:duality}
For every $Y>0$ and all $n_1,n_2\in\cN$,
\[
\K(Y)+\frac{Y}{\sqrt{n_1n_2}}\,\K\Bigl(\frac{n_1n_2}{Y}\Bigr)
=-\frac{f(0)}{2}\,(Y+n_1)\,\one_{n_1=n_2}.
\]
\end{lemma}

The second expresses the quadratic form associated with $\K(Y)$ as a sum of squares. For squarefree $r\ge1$, an integer $h\ge1$, an odd squarefree divisor
$q$ of $h$, and $n\in\cN$, put
\begin{equation}\label{eq:psidef}
\psi_{r,h,q}(n)=\one_{q\mid n}\leg{r}{n/q}\,
\mu\bigl((h,n/q)\bigr)\,\varphi\bigl((h,n/q)\bigr).
\end{equation}
In particular, $\psi_{r,1,1}(n)=\tleg rn$.

\begin{lemma}\label{lem:squares}
For every $Y>0$ and all $n_1,n_2\in\cN$,
\begin{equation}\label{eq:Kexp}
\K(Y)=\sumflat_{r\ge1}\,\sum_{h\ge1}\frac1h\,W\Bigl(\frac{rh^2}{Y}\Bigr)
\sumflat_{\substack{q\mid h\\ 2\nmid q}}q\,(r,q)\,
\psi_{r,h,q}(n_1)\,\psi_{r,h,q}(n_2),
\end{equation}
where the series converges absolutely. Consequently, for any complex numbers
$(c_n)_{n\in\cN}$,
\begin{equation}\label{eq:Kform}
\sum_{n_1,n_2\in\cN}\overline{c_{n_1}}c_{n_2}\K(Y)
=\sumflat_{r\ge1}\,\sum_{h\ge1}\frac1h\,W\Bigl(\frac{rh^2}{Y}\Bigr)
\sumflat_{\substack{q\mid h\\ 2\nmid q}}q\,(r,q)\,
\Bigl|\sum_{n\in\cN}c_n\psi_{r,h,q}(n)\Bigr|^2 .
\end{equation}
Every term on the right of \eqref{eq:Kform} is non-negative, and the terms
with $h=1$ contribute
\[
\sumflat_{r\ge1}W\Bigl(\frac rY\Bigr)\Bigl|\sum_{n\in\cN}c_n\leg rn\Bigr|^2 .
\]
\end{lemma}

The third property states that the dual sum becomes a non-negative quadratic form once a Gaussian weight is inserted.

\begin{lemma}\label{lem:dual}
For every $Y>0$ and any complex numbers $(c_n)_{n\in\cN}$,
\[
\sum_{n_1,n_2\in\cN}\overline{c_{n_1}}c_{n_2}
\exp\Bigl(-\frac{(\log n_1-\log n_2)^2}{4}\Bigr)
\frac{Y}{\sqrt{n_1n_2}}\,\K\Bigl(\frac{n_1n_2}{Y}\Bigr)\ge0 .
\]
\end{lemma}

\begin{proof}[Proof of Theorem~\ref{thm:main}]
We first assume that $(a_n)$ is supported on a single residue class modulo~$4$, and
let $\cN$ be the set of odd squarefree $n\sim N$ in that class. For
$n\in\cN$ put
\[
u_n=\log\frac{n}{\sqrt2\,N},\qquad c_n=a_n\exp\Bigl(\frac{u_n^2}{4}\Bigr),
\]
so that $|u_n|\le\tfrac12\log2$. Consider the quadratic form
\[
Q=\sum_{n_1,n_2\in\cN}\overline{c_{n_1}}c_{n_2}
\exp\Bigl(-\frac{(u_{n_1}-u_{n_2})^2}{4}\Bigr)\K(2M).
\]
Expanding the Gaussian factor, we obtain it is 
\[
\begin{aligned}   
    &=\sum_{n_1,n_2\in\mathcal N}
    \overline{a_{n_1}}{a_{n_2}}
    \exp\left(\frac{u_{n_1}u_{n_2}}{2}\right)
    K_{n_1,n_2}(2M)\\
    &=\sum_{j\geq0}\frac{1}{2^j j!}
    \sum_{n_1,n_2\in\mathcal N}
    \overline{a_{n_1}}u_{n_1}^j
    {a_{n_2}}u_{n_2}^j
    K_{n_1,n_2}(2M).
\end{aligned}
\]
By Lemma~\ref{lem:squares}, each inner sum is non-negative. We retain the term $j=0$ and, in \eqref{eq:Kform}, the terms with $h=1$. Since $r/(2M)\in[1/2,1)$ for $r\sim M$, we find 
\begin{equation}\label{eq:Qlower}
Q\ge\sumflat_{r\ge1}W\Bigl(\frac{r}{2M}\Bigr)
\Bigl|\sum_{n\in\cN}a_n\leg rn\Bigr|^2
\ge\Bigl(\min_{1/2\le x\le1}W(x)\Bigr)
\sumflat_{m\sim M}\,\Bigl|\sum_{n\in\cN}a_n\leg mn\Bigr|^2 .
\end{equation}

On the other hand, note that $\log n_1-\log n_2=u_{n_1}-u_{n_2}$.
By Lemma~\ref{lem:dual} with $Y=2M$, adding the dual form can only increase $Q$. The resulting quadratic form is diagonal by Lemma~\ref{lem:duality}. Thus
\begin{align}
Q&\le\sum_{n_1,n_2\in\cN}\overline{c_{n_1}}c_{n_2}
\exp\Bigl(-\frac{(u_{n_1}-u_{n_2})^2}{4}\Bigr)
\biggl(\K(2M)+\frac{2M}{\sqrt{n_1n_2}}\,
\K\Bigl(\frac{n_1n_2}{2M}\Bigr)\biggr)\notag\\
&=\frac{|f(0)|}{2}\sum_{n\in\cN}(2M+n)\,|c_n|^2
\le|f(0)|\exp\Bigl(\frac{(\log2)^2}{8}\Bigr)(M+N)\sum_{n\in\cN}|a_n|^2 .
\label{eq:Qupper}
\end{align}
The last inequality follows from $2M+n\le2(M+N)$ and
$|c_n|^2=|a_n|^2\exp(u_n^2/2)\le |a_n|^2\exp((\log2)^2/8)$.

For a single residue class, \eqref{eq:Qlower} and \eqref{eq:Qupper} give the desired bound with constant
\[
    \frac{|f(0)|\exp\big((\log 2)^2/8\big)}
    {\displaystyle\min_{1/2\leq x\leq1}W(x)}.
\] 
For general sequences, splitting into the two odd residue
classes modulo $4$ and applying the inequality
$|z_1+z_2|^2\leq 2(|z_1|^2+|z_2|^2)$
costs at most a factor of $2$. In view of \eqref{eq:const}, this completes the proof.
\end{proof}

\subsection{Proof of Lemma~\ref{lem:duality}}
For each prime $p\mid g$, put
$\delta_p(d)=\one_{p\nmid d}+p\,\one_{p^2\mid d}$, so that
$\F(d)=\tleg d\ell\prod_{p\mid g}\delta_p(d)$. Since $\ell\equiv1\pmod4$, the function $\F$ is even and periodic modulo $n_1n_2$. We first show that it is invariant under the normalized finite Fourier transform, that is, for every $k\in\mathbb{Z}$,
\begin{equation}\label{eq:selfdual}
\frac{1}{\sqrt{n_1n_2}}\sum_{d\bmod n_1n_2}\F(d)\,
e\Bigl(\frac{kd}{n_1n_2}\Bigr)=\F(k).
\end{equation}

As the moduli $\ell$ and $p^2$ for $p\mid g$ are pairwise coprime, the Chinese remainder theorem gives the following factorization of the left-hand side of \eqref{eq:selfdual}:
\[
\frac{1}{\sqrt\ell}\sum_{d\bmod\ell}\leg d\ell
e\Bigl(\frac{k\overline{g^2}\,d}{\ell}\Bigr)
\ \prod_{p\mid g}\,\frac1p\sum_{d\bmod p^2}\delta_p(d)\,
e\Bigl(\frac{ku_pd}{p^2}\Bigr),
\]
where $\overline{g^2}$ denotes the inverse of $g^2$ modulo $\ell$ and $u_p$ the
inverse of $n_1n_2/p^2$ modulo~$p^2$. The character $\tleg{\cdot}{\ell}$ is primitive and even with
Gauss sum $\sqrt\ell$ \cite[Section~3.5]{IK}. The first factor is therefore
$\tleg{k\overline{g^2}}{\ell}=\tleg k\ell$. For $p\mid g$, the evaluation of
the Ramanujan sum modulo $p^2$ yields
\[
\frac1p\sum_{d\bmod p^2}\delta_p(d)\,e\Bigl(\frac{ku_pd}{p^2}\Bigr)
=\frac1p\Bigl(\bigl(p^2\,\one_{p^2\mid k}-p\,\one_{p\mid k}\bigr)+p\Bigr)
=\delta_p(k).
\]
This proves \eqref{eq:selfdual}.

Since both $f$ and $\wh f=-f$ are continuous and decay as $O((1+|x|)^{-3/2})$, we may apply Poisson summation in each residue class modulo $n_{1}n_{2}$. By \eqref{eq:selfdual}, 
\[
\sum_{d\in\Z}\F(d)\,f\Bigl(\frac dY\Bigr)
=\frac{Y}{\sqrt{n_1n_2}}\sum_{k\in\Z}\F(k)\,
\wh f\Bigl(\frac{kY}{n_1n_2}\Bigr)
=-\frac{Y}{\sqrt{n_1n_2}}\sum_{k\in\Z}\F(k)\,
f\Bigl(\frac{kY}{n_1n_2}\Bigr).
\]
Separating the zero terms and using evenness, this identity becomes 
\begin{align*}
    2K_{n_{1},n_{2}}(Y)+\frac{2Y}{\sqrt{n_{1}n_{2}}}K_{n_{1},n_{2}}\Bigl(\frac{n_{1}n_{2}}{Y}\Bigr)=-f(0)F_{n_{1},n_{2}}(0)\Bigl(1+\frac{Y}{\sqrt{n_{1}n_{2}}}\Bigr).
\end{align*}
The assertion now follows from $\F(0)=g\,\one_{\ell=1}=n_1\one_{n_1=n_2}$.\qed

\subsection{Proof of Lemma~\ref{lem:squares}}
Fix $n_1,n_2\in\cN$. For squarefree $r\ge1$ and any integer $h\ge1$, write
\[
\Lambda_{r,h}=\sumflat_{\substack{q\mid h\\ 2\nmid q}}q\,(r,q)\,
\psi_{r,h,q}(n_1)\,\psi_{r,h,q}(n_2).
\]
We claim that for every integer $b\geq 1$,
\begin{equation}\label{eq:local}
\F(rb^2)=\sum_{h\mid b}\frac{\varphi(b/h)}{b/h}\frac{\Lambda_{r,h}}{h},
\end{equation}
which we establish by comparing the local factors on either side.

By \eqref{eq:FKdef} and squarefreeness of $r$, the left-hand side of \eqref{eq:local} factors as  $\prod_p\alpha_p$, where $\alpha_{2}=1$ and, for odd primes $p$,
\[
\alpha_p=
\begin{cases}
\leg{r}{(n_1,p)}\leg{r}{(n_2,p)}, & p\nmid b,\\[2mm]
\one_{p\nmid n_1n_2}+p\,\one_{p\mid g}, & p\mid b.
\end{cases}
\]
Indeed, each $p\mid\ell$ contributes $\tleg rp\one_{p\nmid b}$, whereas $p\mid g$ contributes
$\one_{p\nmid r}=\tleg rp^2$ if $p\nmid b$, and $p$ otherwise. 

To factor the right-hand side of \eqref{eq:local}, we observe that, since $n\in\cN$ is odd and squarefree, \eqref{eq:psidef} gives
\[
\psi_{r,h,q}(n)=\prod_{\substack{p>2\\ p\nmid h}}\leg{r}{(n,p)}\,
\prod_{\substack{p>2\\ p\mid h,\ p\nmid q}}\beta_p(n)\,\prod_{p\mid q}\one_{p\mid n},
\] where \[
\beta_p(n)=\one_{p\nmid n}-(p-1)\leg rp\one_{p\mid n}.
\]
By the multiplicativity of the weights $\varphi(b/h)/(b/h)$, $1/h$ and $q(r,q)$, the right-hand side of \eqref{eq:local} is a product of local factors $L_p$. If
$p\nmid b$, then $L_p=\alpha_p$. Suppose now that $p^e\,\|\,b$ with $e\ge1$. Using the identity
\[
\sum_{j=1}^{e}\frac{\varphi(p^{e-j})}{p^{e-j}}\cdot\frac{1}{p^{j}}=\frac1p ,
\]
we obtain $L_2=1$ and for odd $p$,
\[
L_p=\Bigl(1-\frac1p\Bigr)\leg{r}{(n_1,p)}\leg{r}{(n_2,p)}
+\frac1p\,\beta_p(n_1)\beta_p(n_2)+(r,p)\,\one_{p\mid g}.
\]
If $p\nmid n_1n_2$, then $L_{p}=1$. If $p$ divides exactly one of $n_1,n_2$, the first two terms cancel and $L_p=0$. Finally, if $p\mid g$, then
\[
L_p=\Bigl(1-\frac1p\Bigr)\one_{p\nmid r}+\frac{(p-1)^2}{p}\,\one_{p\nmid r}
+(r,p)=(p-1)\,\one_{p\nmid r}+(r,p)=p .
\]
Thus $L_p=\alpha_p$ in all cases and \eqref{eq:local} holds.

Every integer $d\ge1$ has a unique representation $d=rb^2$ with $r$
squarefree. Inserting \eqref{eq:local} into the definition of $K_{n_{1},n_{2}}(Y)$ and making the change of variables
$b=hb'$, we obtain
\begin{align*}
    \K(Y)&=\sumflat_{r\ge1}\,\sum_{h\ge1}\frac{\Lambda_{r,h}}{h}
\sum_{b'\ge1}\frac{\varphi(b')}{b'}\,f\Bigl(\frac{rh^2b'^2}{Y}\Bigr)\\ &=\sumflat_{r\geq 1}\,\sum_{h\geq 1}\frac{\Lambda_{r,h}}{h}W\Bigl(\frac{rh^2}{Y}\Bigr),
\end{align*}
which is \eqref{eq:Kexp}. Here the rearrangement is justified because the product
$\psi_{r,h,q}(n_1)\psi_{r,h,q}(n_2)$ vanishes unless $q\mid g$, so that
$\Lambda_{r,h}\ll_{n_1,n_2}1$ while
$f(rh^2b'^2/Y)\ll_Y(rh^2b'^2)^{-3/2}$.

Finally, \eqref{eq:Kform} follows on multiplying \eqref{eq:Kexp} by
$\overline{c_{n_1}}c_{n_2}$ and summing over $n_1,n_2\in\cN$. All terms on its right-hand side are
non-negative by the positivity of $W$. The assertion concerning the contribution of $h=1$ follows from
$\psi_{r,1,1}(n)=\tleg rn$.\qed

\subsection{Proof of Lemma~\ref{lem:dual}}
Applying \eqref{eq:Kexp} we find that 
\begin{equation}\label{Q:lem_2.4}
    \begin{aligned}
    \mathcal{Q}:&=\sum_{n_1,n_2\in\cN}\overline{c_{n_1}}c_{n_2}
\exp\Bigl(-\frac{(\log n_1-\log n_2)^2}{4}\Bigr)
\frac{Y}{\sqrt{n_1n_2}}\,\K\Bigl(\frac{n_1n_2}{Y}\Bigr)\\ &=\sumflat_{r\geq 1}\,\sum_{h\geq 1}\frac{1}{h}\sumflat_{\substack{q\mid h\\ 2\nmid q}}q(r,q)\sum_{n_{1},n_{2}\in\cN}\overline{c_{n_1}}c_{n_2}\\ &\qquad\times\exp\Bigl(-\frac{(\log n_1-\log n_2)^2}{4}\Bigr)\frac{Y}{\sqrt{n_1n_2}}\,W\Bigl(\frac{rh^{2}Y}{n_{1}n_{2}}\Bigr)\psi_{r,h,q}(n_1)\psi_{r,h,q}(n_2).
\end{aligned}
\end{equation}
For fixed $r$ and $h$, put $z=rh^{2}Y$, and \eqref{eq:Wrep} gives
\[
\frac{Y}{\sqrt{n_1n_2}}\,W\Bigl(\frac{z}{n_1n_2}\Bigr)
=\frac{Y}{\sqrt z}\int_{\R}
\exp\Bigl(-\frac{(\log n_1+\log n_2-2w)^2}{4}\Bigr)\dd\nu(t),
\]
where $w=\frac{\log z-t}{2}$. The Gaussian here and the one in \eqref{Q:lem_2.4} separate $n_1$ and $n_2$ by the identity
\[
(\log n_1-\log n_2)^2+(\log n_1+\log n_2-2w)^2
=2(\log n_1-w)^2+2(\log n_2-w)^2 .
\]
Thus, on writing $\phi_{r,h,t}(n)=\exp\bigl(-\tfrac12(\log n-w)^2\bigr)$, one has
\[
\exp\Bigl(-\frac{(\log n_1-\log n_2)^2}{4}\Bigr)
\frac{Y}{\sqrt{n_1n_2}}\,W\Bigl(\frac{z}{n_1n_2}\Bigr)
=\frac{Y}{\sqrt z}\int_{\R}\phi_{r,h,t}(n_1)\,\phi_{r,h,t}(n_2)\dd\nu(t).
\]
Finally, we substitute this back into \eqref{Q:lem_2.4} and obtain
\[
\mathcal Q=\sqrt{Y}\sumflat_{r\ge1}\frac{1}{\sqrt{r}}\sum_{h\ge1}\frac{1}{h^2}
\sumflat_{\substack{q\mid h\\ 2\nmid q}}q\,(r,q)
\int_{\R}\Bigl|\sum_{n\in\cN}c_n\,\phi_{r,h,t}(n)\,\psi_{r,h,q}(n)\Bigr|^2
\dd\nu(t).
\]
The positivity of $\nu$ gives $\mathcal Q\ge0$.\qed

\section{Construction of the weight}\label{sec:weight}

To prove Proposition~\ref{prop:weight}, we shall construct $f$ through its Mellin transform and express $\sqrt{x}\,W(x)$ as the convolution of a Gaussian with a positive measure on $\R$. We begin with an integral representation of the completed zeta-function
\begin{align}\label{eq:def_xi}
    \xi(s)=\tfrac{1}{2}s(s-1)\pi^{-s/2}\Gamma(s/2)\zeta(s).
\end{align}

%For an even function $f$, the Mellin transform of its Fourier transform satisfies \[\widetilde{\widehat{f}}(s)=G(s)\widetilde{f}(1-s)/
%G(1-s).\] Thus, the condition $\widehat{f}=-f$ is equivalent to requiring that $\widetilde{f}(s)/G(s)$ be anti-invariant under the involution $s\mapsto 1-s$. On the other hand, taking Mellin transform formally in \eqref{eq:Wdef} gives
%\begin{equation}\label{ratio}
%       \widetilde{W}(s)=\frac{\zeta(2s)}{\zeta(1+2s)}\widetilde{f}(s).
%\end{equation}
%To eliminate the denominator symmetrically with respect to $s\mapsto 1-s$, we introduce $\xi(1+2s)\xi(3-2s)$. This choice is particularly useful because $\xi(s)$ admits a Mellin integral representation with a strictly positive kernel, as established below.

\begin{lemma}\label{lem:xi-kernel}
There is a smooth, strictly positive function \(J\) on \((0,\infty)\)
which decays rapidly at both endpoints and satisfies
\begin{equation}\label{eq:xi-kernel}
  \xi(s)=\int_0^\infty J(x)x^s\,\frac{\dd x}{x}
  \qquad (s\in\mathbb C).
\end{equation}
\end{lemma}

\begin{proof}
Put \(\omega(x)=\sum_{j\ge1}e^{-\pi j^2x^2}\) and
\(J(x)=x(x\omega(x))''\). For \(x\ge1\), we have 
\[
  J(x)=\sum_{j\ge1}2\tau_j(2\tau_j-3)e^{-\tau_j},\qquad \tau_j=\pi j^2x^2\geq \pi,
\]
so every term is strictly positive; hence $J(x)>0$ for $x\geq 1$ and $J(x)$ decays rapidly as $x\to\infty$. Differentiating the theta transformation formula
\(x\omega(x)=\omega(1/x)+(1-x)/2\) twice yields \[J(x)=x^{-1}J(1/x),\] whence $J(x)$ is strictly positive on $(0,\infty)$ and decays rapidly as $x\to 0^{+}$ as well as $x\to\infty$.

The same transformation formula shows that \(x\omega(x)\) and its
derivative are bounded near zero. Thus, for \(\operatorname{Re}s>1\),
two integrations by parts give
\[
  \int_0^\infty J(x)x^s\,\frac{\dd x}{x}
  =s(s-1)\int_0^\infty\omega(x)x^{s-1}\,\dd x
  =\xi(s),
\]
where the last equality follows by termwise integration.
The integral on the left defines an entire function, so
\eqref{eq:xi-kernel} holds throughout \(\mathbb C\).
\end{proof}

\begin{proof}[Proof of Proposition \ref{prop:weight}]
For convenience, we denote \(G(s)=\pi^{-s/2}\Gamma(s/2)\). 
For an even function \(f\), one has  
\[
  \frac{\widetilde{\widehat f}(s)}{G(s)}
  =\frac{\widetilde f(1-s)}{G(1-s)}.
\]
Thus \(\widehat f=-f\) requires \(\widetilde f(s)/G(s)\)
to change sign under \(s\mapsto1-s\), while \eqref{eq:Wdef} formally gives
\begin{equation}\label{eq:weight-quotient}
  \widetilde W(s)=\frac{\zeta(2s)}{\zeta(1+2s)}\,\widetilde f(s).
\end{equation}

To cancel the denominator in \eqref{eq:weight-quotient}, we include
the factor \(\xi(1+2s)\) in \(\widetilde f(s)\). To complete
\(\zeta(2s)\) we also need a factor \(\Gamma(s)\), which we obtain by pairing the gamma factor in \(G(s)\) with \(\Gamma((1+s)/2)\) through Legendre's duplication formula
\begin{align}\label{eq:duplication_formula}
    \Gamma(s/2)\Gamma((1+s)/2)=2^{1-s}\sqrt{\pi}\,\Gamma(s).
\end{align}
Accordingly, put \(H(s)=\Gamma((1+s)/2)\xi(1+2s)\)
and define
\begin{equation}\label{eq:psi-weight}
  \Psi(s)=(s-\tfrac12)G(s)H(s)H(1-s)\exp\bigl((s-\tfrac{1}{2})^{2}\bigr).
\end{equation}
The product \(H(s)H(1-s)\) is invariant under \(s\mapsto1-s\), so
\(\Psi(s)/G(s)\) has the required anti-symmetry. For \(x>0\) we set
\[
  f(x)=\frac{1}{2\pi i}
  \int_{1/2-i\infty}^{1/2+i\infty}\Psi(s)x^{-s}\,\dd s.
\]

In the strip $-1<\operatorname{Re} s<2$, $\Psi(s)$ is holomorphic apart from a simple pole at $s=0$ with residue $-e^{1/4}H(0)H(1)<0$ and it decays rapidly on vertical lines.
Shifting the contour to $\operatorname{Re} s=-1/2$ or $\operatorname{Re} s=3/2$, according to $0<x<1$ or $x\geq 1$, yields
\[
 f(x)=
 \begin{cases}
 -e^{1/4}H(0)H(1)+O(x^{1/2}),&0<x\le1,\\
 O(x^{-3/2}),&x\ge1 .
 \end{cases}
\]
The same contour shift applied to the integral for $f'(x)$ gives $f'(x)\ll x^{-1/2}$ for $0<x\leq 1$ and $f'(x)\ll x^{-5/2}$ for $x\geq 1$.

Since \(\Psi(\bar s)=\overline{\Psi(s)}\), the function \(f\) is real.
We set \(f(0)=-e^{1/4}H(0)H(1)\) and extend \(f\) to an even function on $\R$. Then \(f\) is continuous
and integrable on \(\mathbb R\), and
\(f'\in L^1(\mathbb R\setminus\{0\})\). By Mellin inversion,
\(\widetilde f(s)=\Psi(s)\) for \(0<\operatorname{Re}s<3/2\).

We next verify that \(\widehat f=-f\). Integration by parts shows
that \(\widehat f(y)\ll(1+|y|)^{-1}\). Hence the Mellin transform
of \(\widehat f\) converges absolutely in the strip
\(0<\operatorname{Re}s<1\). Fix \(s\) in this strip and write
\(\sigma=\operatorname{Re}s\). For \(T>0\), Fubini's theorem gives
\[
  \int_0^T\widehat f(y)y^{s-1}\,\dd y
  =2\int_0^\infty f(x)
    \left(\int_0^T\cos(2\pi xy)y^{s-1}\,\dd y\right)\dd x.
\]
The inner integral is \(O_s(x^{-\sigma})\) uniformly in \(T\).
Indeed, the substitution \(v=xy\) reduces this bound to the
convergence of \(\int_0^\infty\cos(2\pi v)v^{s-1}\,\dd v\).
Since \(x^{-\sigma}f(x)\) is integrable on \((0,\infty)\), we may
let \(T\to\infty\) by dominated convergence. Consequently, one has 
\[
  \begin{aligned}
    \widetilde{\widehat f}(s)
      &=2(2\pi)^{-s}\Gamma(s)\cos(\pi s/2)\Psi(1-s)\\
      &=\frac{G(s)}{G(1-s)}\Psi(1-s)=-\Psi(s),
  \end{aligned}
\]
where the last equality follows from \eqref{eq:psi-weight}.
The uniqueness of the Mellin transform gives \(\widehat f=-f\) almost
everywhere on \((0,\infty)\). In particular, the identity holds on \(\mathbb R\) because both $f$ and $\widehat{f}$ are even and continuous.

In the region $1/2<\operatorname{Re} s<3/2$, we see that \eqref{eq:weight-quotient} holds, since absolute convergence justifies termwise integration in \eqref{eq:Wdef}. Substituting \eqref{eq:psi-weight} into \eqref{eq:weight-quotient}
and applying \eqref{eq:def_xi} and \eqref{eq:duplication_formula},
%$\Gamma(s/2)\Gamma((1+s)/2)=2^{1-s}\sqrt{\pi}\,\Gamma(s)$,
%$(s-\tfrac{1}{2})\zeta(2s)=\pi^s\xi(2s)/(2s\Gamma(s))$, and
%$\xi(1+2s)/\zeta(1+2s)=2s\pi^{-1/2-s}\Gamma(3/2+s)$, 
we obtain
\begin{equation}\label{transform}
 \widetilde{W}(s)=\exp\bigl((s-\tfrac{1}{2})^2\bigr) Z(s),
 \qquad
 Z(s)=2(2\sqrt{\pi})^{-s}\Gamma(3/2+s)\Gamma(1-s/2)\xi(2s)\xi(3-2s).
\end{equation}

To prove \eqref{eq:Wrep}, we express \(Z(s)/(2\sqrt{\pi})\) as a bilateral Laplace transform
in the variable \(z=s-\tfrac12\). By Euler's integral for $\Gamma$ and
Lemma~\ref{lem:xi-kernel}, the two gamma factors and the two
\(\xi\)-factors in \eqref{transform} are all of the form
\[
  \int_0^\infty e^{z(b\log x)}\,x^a K(x)\,\frac{\dd x}{x},
  \qquad K(x)=e^{-x}\ \text{or}\ J(x),
\]
with \(a>0\) and $b\in\R$. All four integrals converge absolutely in the strip $-3/2<\operatorname{Re} s<2$. Thus, each of the four factors is the transform of a finite positive measure on $\R$, namely the image of \(x^aK(x)\,\dd x/x\) under \(x\mapsto
b\log x\). Let \(\mu\) denote the convolution of these four measures. Noticing that $2(2\sqrt{\pi})^{-s-1}=2(2\sqrt{\pi})^{-3/2}e^{-z\log(2\sqrt{\pi})}$, we define \(\nu\) to be \(2(2\sqrt{\pi})^{-3/2}\) times the translate of \(\mu\) by \(-\log(2\sqrt{\pi})\). It follows that
\begin{equation}\label{eq:weight-measure}
  \int_{\mathbb R} e^{(s-1/2)t}\,\dd \nu(t)
  =\frac{Z(s)}{2\sqrt\pi}
  \qquad (-3/2<\operatorname{Re}s<2).
\end{equation}
On $\operatorname{Re} s=1$, \eqref{transform}, \eqref{eq:weight-measure}, and Fubini's
theorem yield
\begin{align*}
 \widetilde{W}(s)
 &=2\sqrt{\pi}\int_{\R}
    \exp\bigl((s-\tfrac{1}{2})^2+(s-\tfrac{1}{2})t\bigr)\dd\nu(t) \\
 &=\int_{\R}\biggl(\int_0^\infty
    \frac{\exp(-(\log x-t)^2/4)}{\sqrt{x}}\,x^s\frac{\dd x}{x}\biggr)\dd\nu(t)
  =\int_0^\infty\biggl(\frac{1}{\sqrt{x}}\int_{\R}
    e^{-(\log x-t)^2/4}\dd\nu(t)\biggr)x^s\frac{\dd x}{x},
\end{align*}
which proves \eqref{eq:Wrep} by the uniqueness of the Mellin transform and the continuity of $W$ on $(0,\infty)$.

It remains to establish the numerical bound \eqref{eq:const}. Put \(Z_j=Z(j)\)
and let \(T\) be a random variable with law \(\nu/\nu(\mathbb R)\). Writing $\E$ for the corresponding expectation, we deduce from \eqref{eq:weight-measure} that
\[
 \nu(\mathbb R)=\frac{Z_{1/2}}{2\sqrt\pi},\qquad
 \mathbb E e^{-T/2}=\frac{Z_0}{Z_{1/2}},\qquad
 \mathbb E e^{T/2}=\frac{Z_1}{Z_{1/2}}.
\]
By Jensen's inequality for the probability measure $\nu/\nu(\R)$ and the bound
\(v^2/4\le e^{v/2}+e^{-v/2}-2\),
\begin{equation}\label{eq:sw-lower}
 \sqrt x\,W(x)
 \ge \frac{Z_{1/2}}{2\sqrt\pi}
     \exp\!\left(-\tfrac14\mathbb E[(T-\log x)^2]\right)
 \ge \frac{Z_{1/2}}{2\sqrt\pi}
     \exp\!\left(2-\frac{Z_0\sqrt x+Z_1/\sqrt x}{Z_{1/2}}\right).
\end{equation}
The formula for \(Z\) in \eqref{transform} gives
\(Z_0=H(0)H(1)=e^{-1/4}|f(0)|\) and
\[
 Z_0=\frac{3\zeta(3)}{4\sqrt\pi}<0.51,\qquad
 Z_{1/2}=\frac{\pi^{3/4}\Gamma(3/4)}{6\sqrt2}>0.34,\qquad
 Z_1=\frac{\pi^{3/2}}{16}<0.35.
\]
Here we have used \(\zeta(3)<1.203\) and \(\Gamma(3/4)>1.225\).
Moreover, the convexity of the function $u\mapsto Z_{0}e^{u/2}+Z_{1}e^{-u/2}$ on $[\log(1/2),0]$ implies that
\[
\max_{1/2\le x\le 1}(Z_0\sqrt{x}+Z_1/\sqrt{x})=
\max(Z_0/\sqrt{2}+\sqrt{2}Z_1,Z_0+Z_1)<0.86.
\]
Since \(\sqrt x\le1\) throughout this interval, \eqref{eq:sw-lower}
bounds the left-hand side of \eqref{eq:const} by
\[
 4\sqrt\pi\,\frac{0.51}{0.34}
 \exp\!\left(\frac14+\frac{(\log 2)^2}{8}
                 +\frac{0.86}{0.34}-2\right)<25 .\]
This proves \eqref{eq:const}, and hence completes the proof of Proposition~\ref{prop:weight}.
\end{proof}

\section{Sharpness and bilinear forms}\label{sec:sharp}

\subsection{Sharpness of Theorem~\ref{thm:main}}
Let $\cS$ denote the set of odd squarefree positive integers. For $U,V,B\ge1$ put
\begin{align*}
\cT(U,V,B)&=\bigl\{(m,q,b)\in\cS\times\cS\times\Z:\ m\sim U,\ q\sim V,\
1\le b\le B,\ 2\nmid b,\ (m,qb)=1\bigr\},\\
\cP(U,V)&=\bigl\{(m,q)\in\cS\times\cS:\ m\sim U,\ q\sim V,\ (m,q)=1\bigr\}.
\end{align*}

\begin{lemma}\label{lem:count}
There exists an absolute integer constant $V_0\ge2$ such that
$|\cT(U,V,B)|\gg UVB$ for all $U,V,B\ge V_0$, and $|\cP(U,V)|\gg UV$ for all
$U,V\ge V_0$.
\end{lemma}

\begin{proof}
Let $P_0\ge3$ be a parameter to be chosen below. We first count the triples $(m,q,b)$ of odd
integers with $m\sim U$, $q\sim V$, and $b\le B$ subject to the conditions
\begin{align}\label{condition:lem_4.1}
    p^2\nmid m,\qquad p^2\nmid q,\qquad p\nmid(m,qb)
\end{align}
for every prime $3\le p\le P_0$. These conditions depend only on the residues
of $m$, $q$, and $b$ modulo $2\prod_{p\le P_0}p^2$, and for each $p$ they
exclude a proportion at most $4/p^2$ of the residue classes modulo $p^2$.
Applying the Chinese remainder theorem and removing triples that do not satisfy some of the conditions in \eqref{condition:lem_4.1} for some $p>P_0$, we get
%\[
%\frac18\prod_{3\le p\le P_0}\Bigl(1-\frac{4}{p^2}\Bigr)UVB
%-O_{P_0}(UV+UB+VB).
%\]
%A triple counted here can fail to lie in $\cT(U,V,B)$ only if, for some prime
%$p>P_0$, one of $p^2\mid m$, $p^2\mid q$, $p\mid(m,q)$, or $p\mid(m,b)$
%holds. For each such prime, the number of triples satisfying any one of these conditions is $O(UVB/p^2)$. It follows that
\[
|\cT(U,V,B)|\ge\frac18\prod_{3\le p\le P_0}\Bigl(1-\frac{4}{p^2}\Bigr)UVB
-O_{P_0}(UV+UB+VB)-O\Bigl(UVB\sum_{p>P_0}\frac{1}{p^2}\Bigr).
\]
Since $\prod_{p\ge3}(1-4/p^2)>0$, we may choose $P_0$ sufficiently large so that the last error term is smaller than half the main term. Fixing $P_0$ and then taking $V_0$ sufficiently large, we obtain the first assertion. The second follows from the first, because the projection
$(m,q,b)\mapsto(m,q)$ from $\cT(U,V,V_0)$ to $\cP(U,V)$ has fibres of cardinality at most~$V_0$.
\end{proof}

Lemma~\ref{lem:count} immediately implies that the factor $M+N$ in Theorem~\ref{thm:main} is sharp in order of magnitude. Indeed, for $M,N\ge V_0$, the bound $|\cP(M,N)|\gg MN$ and averaging imply that there is an integer $n_0\in\cS\cap[N,2N)$ coprime to
$\gg M$ elements $m\in\cS\cap[M,2M)$. Taking $a_n=\one_{n=n_0}$, we see that 
\[
\sumflat_{m\sim M}\,\Bigl|\sum_{n}a_n\leg{m}{n}\Bigr|^2 \geq \sumflat_{\substack{m\sim M\\ 2\nmid m,\,(m,n_0)=1}}1\gg M\sum_{n}|a_{n}|^2.
\]
Similarly, there exists an integer
$m_0\in\cS\cap[M,2M)$ coprime to $\gg N$ elements
$n\in\cS\cap[N,2N)$ and taking $a_n=\tleg{m_0}{n}\one_{(n,m_0)=1}$ gives
\[
\sumflat_{m\sim M}\,\Bigl|\sum_{n}a_n\leg{m}{n}\Bigr|^2 \geq\Bigl|\sum_{n}a_{n}\Bigl(\frac{m_0}{n}\Bigr)\Bigr|^2 =\Bigl(\sum_n|a_n|^2\Bigr)^2\gg N\sum_n|a_n|^2 .
\]
%The two choices of coefficients show that neither the $M$-term nor the $N$-term in Theorem~\ref{thm:main} can be dispensed with. This justifies the assertion in Remark~\ref{rem:sharp}.

\subsection{Proof of Corollary~\ref{cor:bilinear}}
We begin with the upper bounds. Let $U$ and $V$ run over powers of~$2$. For sequences $(\alpha_m)$ and $(\beta_n)$ supported on odd
squarefree integers and bounded in modulus by~$1$, the Cauchy--Schwarz inequality and Theorem~\ref{thm:main} give
\[
\biggl|\sum_{m\sim U}\sum_{n\sim V}\alpha_m\beta_n\leg mn\biggr|
\le U^{1/2}\bigl(25\,(U+V)\,V\bigr)^{1/2}
\ll U\sqrt V+V\sqrt U .
\]
Summing over $U\le M$ and $V\le N$, we obtain the upper bound in \eqref{eq:Bsf}.

To remove the squarefree restriction, write $m=rb_1^2$ and $n=qb_2^2$, with $r$ and $q$ squarefree. For odd $m$ and $n$, we have
\[
\leg{rb_1^2}{qb_2^2}
=\leg rq\,\one_{(r,b_2)=1}\,\one_{(q,b_1)=1}\,\one_{(b_1,b_2)=1}.
\]
For fixed $b_1$ and $b_2$, the first two indicator functions can be absorbed into the coefficients and therefore
\begin{align*}
    \cB(M,N)&\le\sum_{b_1\le\sqrt M}\,\sum_{b_2\le\sqrt N}
\Bsf\Bigl(\frac{M}{b_1^2},\frac{N}{b_2^2}\Bigr)\\
&\ll\sum_{b_1\le\sqrt M}\,\sum_{b_2\le\sqrt N}
\Bigl(\frac{M\sqrt N}{b_1^2\,b_2}+\frac{N\sqrt M}{b_1\,b_2^2}\Bigr)\\ &\ll M\sqrt{N}\log(2N)+N\sqrt{M}\log(2M),
\end{align*}
which is the upper bound in \eqref{eq:B}.

%\subsection{Lower bounds in Corollary~\ref{cor:bilinear}}
To establish the lower bounds, let $(\sigma_q)_{q\in\cS}$ be a family of independent random variables taking the values $1$ and $-1$ with equal probability. For any finitely supported sequence of real numbers $(c_q)$,  H\"older's inequality, together with the fourth moment bound $\E\bigl|\sum_qc_q\sigma_q\bigr|^4\le3\bigl(\sum_qc_q^2\bigr)^2$, gives the following form of
Khintchine's inequality \cite{Khi}:
\begin{equation}\label{eq:Khin}
\E\,\Bigl|\sum_{q}c_q\sigma_q\Bigr|\gg\Bigl(\sum_{q}c_q^2\Bigr)^{1/2}.
\end{equation}

We first establish the lower bound in \eqref{eq:Bsf}. Take $\beta_n=\sigma_n$ for $n\in\cS\cap[1,N]$,
and for each $m\in\cS\cap[1,M]$, choose $\alpha_m=\pm1$ so that
$\alpha_m\sum_n\beta_n\tleg mn\ge0$. Let $\kappa_m$ be the number of $n\in\cS\cap[1,N]$ with $(n,m)=1$. It follows by taking expectations and applying \eqref{eq:Khin} and Lemma~\ref{lem:count} that for $M,N\ge2V_0$,
\[
\Bsf(M,N)\gg\sumflat_{\substack{m\le M\\ 2\nmid m}}\kappa_m^{1/2}\gg\frac{1}{\sqrt N}\sumflat_{\substack{m\le M\\ 2\nmid m}}\kappa_m
\ge\frac{|\cP(M/2,N/2)|}{\sqrt N}\gg M\sqrt N .
\]
Interchanging the roles of $m$ and $n$, with quadratic reciprocity as appropriate, we likewise obtain $\Bsf(M,N)\gg N\sqrt M$ in the same range.

For the lower bound in \eqref{eq:B}, we instead assign a common random sign to all odd integers having the same squarefree part. More precisely, put $\beta_{qb^2}=\sigma_q$ for $q\in\cS$ and odd $b\ge1$ with $qb^2\le N$.
Then for odd $m\le M$, we have
\[
\sum_n\beta_n\leg mn=\sumflat_{\substack{q\le N\\ 2\nmid q}}
\sigma_q\leg mq\gamma_m(q),\qquad
\gamma_m(q)=\#\bigl\{b\le\sqrt{N/q}:\ 2\nmid b,\ (qb,m)=1\bigr\}.
\]
We choose the signs $\alpha_m$ ($m\in\cS$) as before and apply
\eqref{eq:Khin} followed by the Cauchy--Schwarz inequality in the form
$\sum_q\gamma_m(q)q^{-1/2}\ll(\log 2N)^{1/2}
\bigl(\sum_q\gamma_m(q)^2\bigr)^{1/2}$, which gives
\begin{align}\label{eq:bilinear}
    \cB(M,N)\gg\sumflat_{\substack{m\le M\\ 2\nmid m}}
\Bigl(\,\sumflat_{\substack{q\le N\\ 2\nmid q}}\gamma_m(q)^2\Bigr)^{1/2}
\gg\frac{1}{\sqrt{\log(2N)}}
\sumflat_{\substack{m\le M\\ 2\nmid m}}\,
\sumflat_{\substack{q\le N\\ 2\nmid q}}\frac{\gamma_m(q)}{\sqrt q}.
\end{align}
Assume now that $M\ge 2V_0$ and $N\ge 4V_0^3$ and put
$B_V=\lfloor\sqrt{N/(2V)}\rfloor$. Restricting $m$ to $\mathcal{S}\cap[M/2,M)$
and grouping $q$ into dyadic blocks $q\sim V$ over powers of two $V$ with
$V_0\le V\le N/(2V_0^2)$, we have $\sqrt{N/q}\ge B_V\ge V_0$ for all $q\sim V$,
whence \eqref{eq:bilinear} and Lemma~\ref{lem:count} yield
\begin{align*}
    \mathcal{B}(M,N)&\gg\frac{1}{\sqrt{\log(2N)}}\sum_{V_0\le V\le N/(2V_0^2)}\frac{|\cT(M/2,V,B_{V})|}{\sqrt{2V}}\\
&\gg\frac{1}{\sqrt{\log(2N)}}\sum_{V_0\le V\le N/(2V_0^2)}V^{-1/2}\cdot MV\sqrt{\frac{N}{V}}\\
&\gg M\sqrt{N\log(2N)} .
\end{align*}
By interchanging the roles of $m$ and $n$, %and applying quadratic reciprocity, 
we similarly obtain
$\cB(M,N)\gg N\sqrt{M\log(2M)}$ for $N\ge2V_0$ and $M\ge4V_0^3$.

It remains to deal with the range $M,N\ge2$ with $\min(M,N)<4V_0^3$. When $2\le M\le 4V_0^3$ and $N\ge 2$, setting $\alpha_m=\one_{m=1}$
and $\beta_n=1$ (restricted to $\mathcal{S}$ for $\Bsf$) yields both
$\Bsf(M,N)\gg N$ and $\mathcal{B}(M,N)\gg N$, which suffices since
$M\sqrt{N\log(2N)}+N\sqrt{M\log(2M)}\ll N$ for $M\le 4V_0^3$. The case
$2\le N\le 4V_0^3$ follows symmetrically by setting $\beta_n=\one_{n=1}$ and
$\alpha_m=1$. This completes the proof of Corollary~\ref{cor:bilinear}.

\section*{AI Use Declaration}
During the preparation of this work, the authors used chatGPT astra to assist with exploring mathematical arguments, generating preliminary proof drafts, and editorial polishing. All mathematical strategies, proofs, claims, and literature references were thoroughly reviewed, independently verified, and contextualized by the authors, who wrote the final manuscript and take full responsibility for its content and accuracy.

\end{document}